\documentclass[11pt]{article}

\usepackage{amsmath, amssymb, amsthm}
\usepackage{graphicx}
\usepackage{caption}
\usepackage{hyperref}
\usepackage{enumitem}
\usepackage{geometry}
\usepackage{lineno}
\usepackage{ulem}
\usepackage{multicol}
\usepackage{wasysym} 
\usepackage{tikz}
\usetikzlibrary{patterns,patterns.meta}

\newcommand{\Z}{\mathbb{Z}}
\newcommand{\aw}{\operatorname{aw}}
\newcommand{\diam}{\operatorname{diam}}

\usepackage{thm-restate}
\usepackage{thmtools}
\newtheorem{theorem}{Theorem}[section]
\newtheorem*{theorem*}{Theorem} 
\newtheorem{proposition}[theorem]{Proposition}
\newtheorem{lemma}[theorem]{Lemma}
\newtheorem*{lemma*}{Lemma}

\newtheorem{corollary}[theorem]{Corollary}
\newtheorem*{corollary*}{Corollary}

\theoremstyle{remark}

\usepackage{xcolor}

\definecolor{amber}{rgb}{1.0, 0.75, 0.0}

\definecolor{forest}{rgb}{0.0, 0.5, 0.0}

\definecolor{cadmium}{rgb}{0.93, 0.53, 0.18}

\definecolor{byzantine}{rgb}{0.74, 0.2, 0.64}

\definecolor{brilliantrose}{rgb}{1.0, 0.33, 0.64}

\definecolor{caribbeangreen}{rgb}{0.0, 0.8, 0.6}

\definecolor{electriccyan}{rgb}{0.0, 1.0, 1.0}

\definecolor{periwinkle}{rgb}{0.8, 0.8, 1.0}

\definecolor{steelblue}{rgb}{0.27, 0.51, 0.71}

\title{Anti-van der Waerden numbers of products of paths and cycles}
\author{Katie Ansaldi \thanks{\footnotesize{Wabash College, Crawfordsville, IN, USA. Email: \texttt{ansaldik@wabash.edu} }} \and Erin Bela\thanks{\footnotesize{Rochester Institute of Technology, Rochester, NY, USA. Email: \texttt{esbsma@rit.edu} }} \and Anastasia Halfpap\thanks{\footnotesize{Truman State University, Kirksville, MO, USA. Email: \texttt{ahalfpap@truman.edu} }} \and 
Emily Heath\thanks{\footnotesize{California State Polytechnic University, Pomona, CA, USA. Email: \texttt{eheath@cpp.edu}}} \and Grace McCourt\thanks{\footnotesize{University of Rhode Island, Kingston, RI, USA. Email: \texttt{grace.mccourt@uri.edu} }} \and Nathan Warnberg \thanks{\footnotesize{University of Wisconsin-La Crosse, La Crosse, WI, USA. Email: \texttt{nwarnberg@uwlax.edu} }}}
\date{}

\begin{document}

\maketitle
\begin{abstract}
    The anti-van der Waerden number, denoted $\aw([n],k)$, is the minimum number of colors $r$ needed so that every coloring of $[n]$ with exactly $r$ colors contains a rainbow $k$-AP, which is a $k$-term arithmetic progression in which each of the $k$ terms receives a different color. A $k$-AP in a graph is a $k$-tuple of vertices $(x_1, x_2, \dots, x_k)$ such that the distance from $x_i$ to $x_{i+1}$ is the same for all $1 \leq i \leq k-1$. Thus the anti-van der Waerden number of a graph $G$, $\aw(G,k)$, can be defined as the minimum number of colors $r$ needed so that every vertex-coloring of $G$ with exactly $k$ colors contains a rainbow $k$-AP. Note that for the path graph on $n$ vertices $P_n$, $\aw(P_n, k) = \aw([n],k)$.

When $G$ is the Cartesian product of two graphs, it is known that $3 \leq \aw(G,3) \leq 4$, and exact results are known when $G$ is the product of two paths, two cycles, or a path and a cycle. We extend those results to give the exact value of $\aw(G,3)$ when $G$ is a Cartesian product of any number of paths and cycles.
\end{abstract}

\section{Introduction}

Van der Waerden's Theorem \cite{W27}, a foundational result in Ramsey theory from 1927, states that given positive integers $r$ and $k$, any $r$-coloring of $[n]$ for large enough $n\in\mathbb{N}$ contains a monochromatic $k$-term arithmetic progression ($k$-AP), that is, a $k$-AP such that all elements are the same color. The \textit{van der Waerden} number for a given $r, k$ is the smallest such $n$ such that every $r$-coloring of $[n]$ contains a monochromatic $k$-AP.
In 1928, Ramsey~\cite{R} proved the famous Ramsey's theorem, which then led to the idea of finding monochromatic substructures when the edges of a graph are colored.
Conversely, in 1973, Erd\H{o}s et al.~\cite{ESS} introduced the idea of \textit{rainbow} substructures, substructures whose elements are all assigned distinct colors.
The 1973 paper was the genesis of anti-Ramsey theory, as the authors were coloring the edges of graphs and proving the existence of rainbow substructures rather than monochromatic ones.
In 2013, Uherka \cite{U} introduced the {\it anti-van der Waerden number}, denoted $\aw([n],k)$, which is the minimum number of colors $r$ needed so that every coloring of $[n]$ with exactly $r$ colors contains a rainbow $k$-AP. Related questions about rainbow 3-APs had previously been studied in \cite{AF, AM, J} with additional restrictions on the number of times each color could appear. In \cite{DMS}, Butler et al. studied the anti-van der Waerden number for 3-APs in $[n]$ and $\mathbb{Z}_n$, determining the value of $\aw(\Z_n,3)$ based on the prime factorization of $n$ and conjecturing the value of $\aw([n],3)$ which was later proved in \cite{BSY}.  

A {\it $k$-term arithmetic progression} ($k$-AP) in a graph $G$ is a tuple of $k$ vertices $(v_1,v_2,\ldots, v_k)$ where the distance $d(v_i,v_{i+1})=d$ for all $1\leq i <k$. 
A $k$-AP is {\it degenerate} if $v_i=v_j$ for any $i\neq j$. 
An {\it exact $r$-coloring} of $G$ is a coloring of $V(G)$ using all $r$ colors.
If graph $G$ has an exact $r$-coloring $c:V(G) \to [r]$, we say $G$ has a {\it rainbow $k$-AP with respect to $c$} if there exists a $k$-AP $(v_1,\dots, v_k)$ where $c(v_i)\neq c(v_j)$ for all $i\neq j$.
A coloring $c$ of $V(G)$ is {\it rainbow-free} if it has no rainbow $k$-APs.
Throughout this paper, rainbow-free will refer to the absence of rainbow $3$-APs.

The {\it anti-van der Waerden number} $\aw(G,k)$ of a graph $G$ is the minimum number of colors $r$ such that every exact $r$-coloring of $G$ contains a rainbow $k$-AP. 
The study of these numbers is motivated by the observation in \cite{BSSWWY} that the sets of arithmetic progressions on $[n]$ and $\Z_n$ are isomorphic to the sets of non-degenerate arithmetic progressions in $P_n$ and $C_n$, respectively. 
Here we only consider the case in which $k=3$, so any reference to the anti-van der Waerden number of a graph $G$ refers to $\aw(G, 3)$. 

In this paper, we focus on determining the anti-van der Waerden numbers of graph products. 
Given graphs $G=(V,E)$ and $H=(V',E')$, the {\it Cartesian product} $G\square H$ has vertex set $\{(x,y):x\in V, y\in V'\}$ with an edge between $(x,y)$ and $(x',y')$ if and only if $x=x'$ and $yy'\in E'$ or $xx'\in E$ and $y=y'$. 

Berikkyzy et al.~\cite{BSSWWY} conjectured that $\aw(G\square H,3)$ is at most $4$ for any pair of connected graphs $G$ and $H$ of order at least $2$. 
They also determined $\aw(G,k)$ for graphs with small radius and diameters, determined an upper bound on $\aw(T,3)$ for a tree $T$, and found a full characterization for hypercubes graph. The \textit{hypercube} $Q_n$ is the graph with vertex set $V(Q_n) = \{0,1\}^n$ in which two vertices are adjacent if they differ in exactly one coordinate. Note that $Q_n$ is isomorphic to the Cartesian product of $n$ copies of $K_2$.

\begin{theorem}[\cite{BSSWWY}, Theorem 4.4]\label{thm:Q_n} For $n\ge 2$, 
\[\aw(Q_n,3) = \left\{\begin{array}{ll}  3 & \text{if $n$ is even,}\\
        4 & \text{if $n$ is odd.}\end{array}   \right.\]
Further, if $n$ is odd, then there is a unique exact $3$-coloring of $Q_n$ that avoids rainbow $3$-APs.
\end{theorem}

The conjecture that $\aw(G\square H,3) \le 4$ was proved by Rehm, Schulte, and Warnberg \cite{RSW}.

\begin{theorem}[\cite{RSW}, Theorem 4.5]\label{thm:product3or4} If $G$ and $H$ are connected graphs with $|G|,|H| \ge 2$, then

\[\aw(G\square H,3) \le 4.\]
    
\end{theorem}

The same set of authors also determined the anti-van der Waerden number for $3$-APs in Cartesian products of two paths.

\begin{theorem}[\cite{RSW}, Theorem 5.4]\label{thm:pmpn}
For integers $m,n\ge 2$, \[  \aw(P_m\square P_n,3) = \left\{ \begin{array}{ll}   3 & \text{$m = 2$ and $n$ is even, or $m=3$ and $n$ is odd;}\\ 4 & \text{otherwise}.\end{array}\right.\]
\end{theorem}

In \cite{MW}, Miller and Warnberg continued studying $\aw(G\square H,3)$ with a focus on products of the form $G\square C_n$.
In particular, they gave exact results for the product of two cycles and for the product of a cycle with a path.

\begin{theorem}[\cite{MW}, Theorem 3.8]\label{thm:pmcn} If $m\ge 2$, $n\ge3$, then
\[\aw(P_m\square C_n,3) = \left\{\begin{array}{ll}4 & \text{if $n$ is even and $\diam(P_m\square C_n)$ is odd,}\\ 3 & \text{otherwise.}  \end{array}   \right. \]
\end{theorem}

\begin{theorem}[\cite{MW}, Theorem 4.6]\label{thm:cmcn} If  $m,n\ge3$, then
\[\aw(C_m\square C_n,3) = \left\{\begin{array}{ll}4 & \text{if $m$ and $n$ are even and $\diam(C_m\square C_n)$ is odd,}\\ 3 & \text{otherwise.}  \end{array}   \right. \]
\end{theorem}

Interestingly, products with odd cycles have a full characterization.

\begin{theorem}[\cite{MW}, Theorem 4.1]\label{thm:oddcycle} For any integer $k \ge 1$, $\aw(G\square C_{2k+1},3) = 3$ for any connected graph $G$ with $|G| \ge 2$.
\end{theorem}

In this paper, we completely determine the anti-van der Waerden number for $3$-APs in Cartesian products of arbitrarily many paths and cycles.

\begin{restatable}[]{theorem}{PathThm}\label{thm:path product characterization}
Let $G = P_{n_1}\square P_{n_2}\square \cdots \square P_{n_r}$ where $2\le n_1\le n_2\le \cdots \le n_r$ and $r\ge 2$.  Then \[\aw(G,3) = \left\{\begin{array}{ll} 3 & \text{if $\diam(G)$ is even and $n_1\in \{2,3\}$,}\\
4 & \text{otherwise.}\end{array}   \right.\]
\end{restatable}

By Theorem~\ref{thm:oddcycle}, any product involving an odd cycle has been determined.
Thus, the following results finish the complete characterization of path and cycle products.

\begin{restatable}[]{theorem}{PathCycleThm}\label{thm: paths times cycles general characterization}
Let $r,s \geq 1$ and fix $k_1, k_2, \dots, k_s \geq 2$ and $n_1, n_2, \dots, n_r \geq 2$. Set 
\[G = P_{n_1} \square \cdots \square P_{n_r} \square C_{2k_1} \square \cdots \square C_{2k_s}.\] 
Then \[\aw(G,3) = \left\{\begin{array}{ll} 3 & \text{if $\diam(G)$ is even,}\\
4 & \text{if $\diam(G)$ is odd.} \end{array}   \right.\]
\end{restatable}

\begin{restatable}[]{corollary}{CycleCor}\label{cor: cycles product general characterization}
Let $s \geq 2$ and fix $k_1, k_2, \dots, k_s \geq 2$. Set 
\[G = C_{2k_1} \square \cdots \square C_{2k_s}.\] 
Then \[\aw(G,3) = \left\{\begin{array}{ll} 3 & \text{if $\diam(G)$ is even,}\\
4 & \text{if $\diam(G)$ is odd.} \end{array}   \right.\]
\end{restatable}

The paper proceeds as follows. 
Section \ref{sec:tools} introduces graph product notation and fundamental results that impose restrictions for arbitrary rainbow-free colorings of $G\square H$. 
Section \ref{sec: paths 4} provides rainbow-free exact $3$-colorings that show certain products have anti-van der Waerden number of four.
Section \ref{sec: path products} establishes the anti-van der Waerden number for any product of paths.
In particular, Lemma \ref{lem: blue and green antipodes v2} is a powerful result about the structure of rainbow-free colorings of products involving paths and cycles.
Section \ref{sec: cycle products} brings all of these results in concert to characterize any product of any paths and cycles.

\section{Tools}\label{sec:tools}

We will first establish some notation and definitions for graph products. 
Throughout the paper we will often consider the products of the form $G=P_{n_1}\square \cdots \square P_{n_r} \square C_{2k_1} \square \cdots \square C_{2k_s}$.
We label the vertex set as 
\[V(G)=\{(x_1, \ldots, x_{r+s}):1\le x_i\le n_i \text{ for } 1\le i\le r , \, 1 \leq x_i \leq 2k_{i-r} \text{ for } r+1 \leq i \leq r+s\}.\]

\begin{figure}[h]
    \centering

        \begin{tikzpicture}

\draw (-4,0) -- (0,0);
\draw (-3,0.5) -- (1,0.5);
\draw (-4,1.25) -- (0,1.25);
\draw (-3,1.75) -- (1,1.75);
\draw (-3.5,2.5) -- (0.5,2.5);

\draw (0,0) -- (1,0.5) -- (1,1.75) -- (0.5,2.5) -- (0,1.25) -- cycle;
\filldraw[fill = white] (0,0) circle (0.3cm);
\filldraw[fill = white] (1,0.5) circle (0.3cm);
\filldraw[fill = white] (0,1.25) circle (0.3cm);
\filldraw[fill = white] (1,1.75) circle (0.3cm);
\filldraw[fill = white] (0.5,2.5) circle (0.3cm);
\draw (0,0) node{\tiny$(3,1)$};
\draw (1,0.5) node{\tiny$(3,2)$};
\draw (1,1.75) node{\tiny$(3,3)$};
\draw (0.5,2.5) node{\tiny$(3,4)$};
\draw (0,1.25) node{\tiny$(3,5)$};

\draw (-2,0) -- (-1,0.5) -- (-1,1.75) -- (-1.5,2.5) -- (-2,1.25) -- cycle;
\filldraw[fill = white] (-2,0) circle (0.3cm);
\filldraw[fill = white] (-1,0.5) circle (0.3cm);
\filldraw[fill = white] (-2,1.25) circle (0.3cm);
\filldraw[fill = white] (-1,1.75) circle (0.3cm);
\filldraw[fill = white] (-1.5,2.5) circle (0.3cm);
\draw (-2,0) node{\tiny$(2,1)$};
\draw (-1,0.5) node{\tiny$(2,2)$};
\draw (-1,1.75) node{\tiny$(2,3)$};
\draw (-1.5,2.5) node{\tiny$(2,4)$};
\draw (-2,1.25) node{\tiny$(2,5)$};

\draw (-4,0) -- (-3,0.5) -- (-3,1.75) -- (-3.5,2.5) -- (-4,1.25) -- cycle;
\filldraw[fill = white] (-4,0) circle (0.3cm);
\filldraw[fill = white] (-3,0.5) circle (0.3cm);
\filldraw[fill = white] (-4,1.25) circle (0.3cm);
\filldraw[fill = white] (-3,1.75) circle (0.3cm);
\filldraw[fill = white] (-3.5,2.5) circle (0.3cm);
\draw (-4,0) node{\tiny$(1,1)$};
\draw (-3,0.5) node{\tiny$(1,2)$};
\draw (-3,1.75) node{\tiny$(1,3)$};
\draw (-3.5,2.5) node{\tiny$(1,4)$};
\draw (-4,1.25) node{\tiny$(1,5)$};

\end{tikzpicture}
\hspace{0.5 cm}
\begin{tikzpicture}
\draw (-4,0) -- (-3,0.5) -- (-3,1.75) -- (-3.5,2.5) -- (-4,1.25) -- cycle;
\filldraw[fill = white] (-4,0) circle (0.3cm);
\filldraw[fill = white] (-3,0.5) circle (0.3cm);
\filldraw[fill = white] (-4,1.25) circle (0.3cm);
\filldraw[fill = white] (-3,1.75) circle (0.3cm);
\filldraw[fill = white] (-3.5,2.5) circle (0.3cm);

\draw (-4,0) node{\tiny$(1,1)$};
\draw (-3,0.5) node{\tiny$(1,2)$};
\draw (-3,1.75) node{\tiny$(1,3)$};
\draw (-3.5,2.5) node{\tiny$(1,4)$};
\draw (-4,1.25) node{\tiny$(1,5)$};

\draw (-2,1.25) -- (2,1.25);
\filldraw[fill = white] (2,1.25) circle (0.3cm);
\draw (2,1.25) node{\tiny$(3,5)$};
\filldraw[fill = white] (0,1.25) circle (0.3cm);
\draw (0,1.25) node{\tiny$(2,5)$};
\filldraw[fill = white] (-2,1.25) circle (0.3cm);
\draw (-2,1.25) node{\tiny$(1,5)$};
\end{tikzpicture}

    \caption{Left, the Cartesian product $G \square H$ with $G = P_3$ and $H = C_5$. Right, the layers $H_1$ and $G_5$. Note that $H_1 \cong H$ and $G_5 \cong G$.}
    \label{fig:layers}
\end{figure}
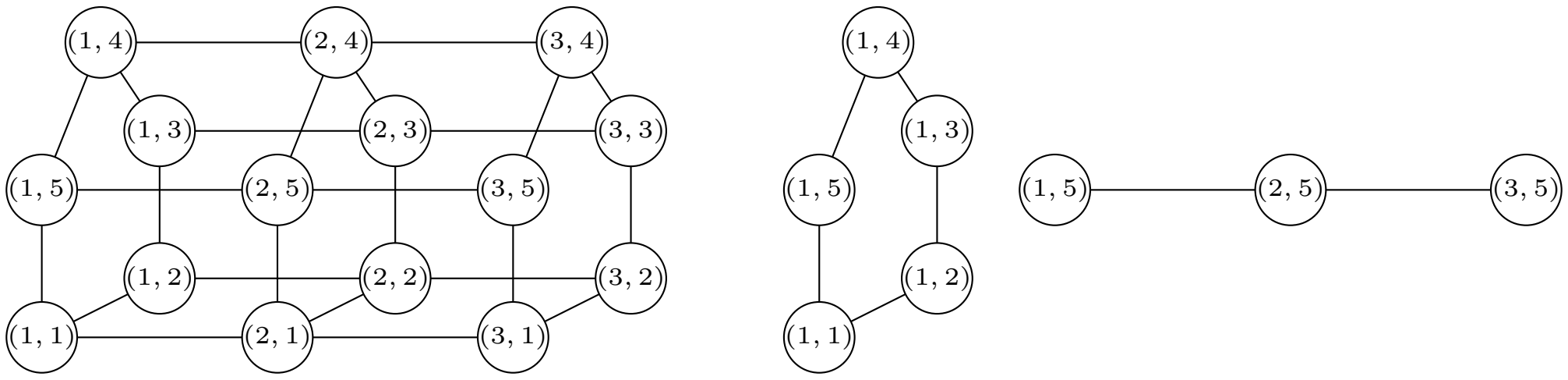

 A subgraph $H$ of $G$ is called {\it isometric} if $d_H(u,v) = d_G(u,v)$ for all $u,v\in V(H)$.
 Isometric subgraphs play an important role when studying anti-van der Waerden numbers because they preserve $3$-APs.
In the Cartesian product $G\square H$, for each $i\in V(H)$, let $G_i\cong G$ denote the subgraph induced by $\{(u,i) \, : \, u\in V(G)\}$ and $H_j\cong H$ denote the subgraph induced by $\{(j,v)\,:\,v\in V(H)\}$.
These subgraphs are called {\it layers} of $G\square H$.
Note that $G_i$ and $H_j$ are isometric subgraphs of $G\square H$. We illustrate a Cartesian product and some representative layers in Figure~\ref{fig:layers}.

The study of  anti-van der Waerden numbers often requires considering arbitrary colorings of $G\square H$.
Although such colorings may appear unstructured, the authors in~\cite{MW} established that rainbow-free colorings of Cartesian products satisfy some powerful structural limitations.  
We include two of those results here, as they will play a central role in the arguments that follow.
In particular, the following lemma shows that any two neighboring copies of $G$ together contain at most two colors.

\begin{lemma}[\cite{MW}, Corollary 2.7]\label{lem:neighbors} If $G$ and $H$ are connected graphs with $|G| \ge 2$ and $|H| \ge 3$, $c$ is an exact rainbow-free $r$-coloring of $G\square H$ with $r\ge 3$ and $v_iv_j\in E(H)$, then \[|c(V(G_i) \cup V(G_j))| \le 2.\]
\end{lemma}

The authors of~\cite{MW} also showed that under certain conditions there is a color that appears in every copy of $G$ in $G\square H$. We will refer to this color as the {\it dominating} color.

        \begin{proposition}[\cite{MW}, Proposition 2.9]\label{prop:dominating}
            If $G$ and $H$ are connected graphs with $|G| \ge 2$ and $|H| \ge 3$, $c$ is a rainbow-free exact $r$-coloring of $G\square H$ with $r\ge 3$, then there is a color in $c(V(G\square H))$ that appears in every copy of $G$.
        \end{proposition}

We now prove a lemma which establishes that under appropriate conditions, a large central portion of $P_n\square G$ must be monochromatic.

 \begin{lemma}\label{lem:generaloverlap}Let $H$ be a connected graph with $|H|\ge 2$ and $P_n$ be the path graph with $n\ge 3$.  
    If $c$ is an exact, rainbow-free $3$-coloring of $G=P_n\square H$ and $\aw(P_{n-\ell}\square H,3) = 3$, then

    \[ \left| c\left( \bigcup_{i=\ell+1}^{n-\ell}V(H_i)    \right) \right| = 1\]

    as long as $2\ell+1 \le n$.
    \end{lemma}
    
    \begin{proof} Let $c$ be an exact rainbow-free $3$-coloring of $G=P_n\square H$.
    Define \[A = \bigcup_{i=1}^{n-\ell} V(H_i) \text{ and } B =\bigcup_{i=\ell+1}^{n} V(H_i).\]

    Observe that \[G[A]\cong P_{n-\ell}\square H \cong G[B].\]

    Since $c$ is rainbow-free and $\aw(P_{n-\ell}\square H,3) = 3$ it follows that $|c(A)|, |c(B)| \le 2$.
    The fact that $c$ is exact implies that $|c(A)\cup c(B)| = 3$.

    By the inclusion-exclusion principle,
\[|c(A) \cap c(B)| = |c(A)| + |c(B)| - |c(A) \cup c(B)| \le 2+2 - 3 = 1.\]

    Since $2\ell +1 \leq n$, we have that $A\cap B\neq \emptyset$. Thus $c(A)\cap c(B)\neq \emptyset$, so $|c(A) \cap c(B)| = 1$.

    Moreover,
    \[
    c(A\cap B)\subseteq c(A)\cap c(B).
    \]
    As
    \(c(A)\cap c(B)\) consists of exactly one color, it follows that $|c(A\cap B)|=1.$

    Therefore,
    \[ \left| c\left( \bigcup_{i=\ell+1}^{n-\ell}V(H_i)    \right) \right| = 1.\]\end{proof}

\section{Constructions}\label{sec: paths 4}

This section determines two families of products of paths and cycles which have an anti-van der Waerden number of four.
The proofs combine explicit rainbow-free exact $3$-colorings, which provide the lower bound, and couple that with the general upper bound for graph products.

\begin{lemma}\label{lem:oddpathcycles4}
Let $r+s \geq 2$ and fix $n_1, n_2, \dots, n_r \geq 2$ and $k_1, k_2, \dots, k_s \geq 2$. Set 
\[G = P_{n_1} \square \cdots \square P_{n_r} \square C_{2k_1} \square \cdots \square C_{2k_s}.\] 

If $\diam(G)$ is odd, then $\aw(G,3) = 4.$
    
\end{lemma}

\begin{proof}
    Let $u = (1,1,\dots, 1)$ and $v = (n_1, \dots, n_r, k_1+1, \dots, k_s+1)$. Consider the exact $3$-coloring $c:V(G) \to \{\textrm{red, blue, green}\}$ defined by

        \[c(x) = \left\{ \begin{array}{ll} \textrm{blue} & \text{if $x=u$},\\
        \textrm{green} & \text{if $x=v$},\\
        \textrm{red} & \text{else}. \end{array}\right.\]

See Figure \ref{fig:odddiam} for an illustration of coloring $c$.
Note that the distance between $u$ and $v$ is the diameter of $G$, say $\diam(G) = d$, which is odd. 
Due to the structure of the Cartesian product of paths and cycles, for any vertex $x \in V(G) \setminus \{u,v\}$, there is a $u-v$ path $P$ of length $d$ which passes through $x$. 
Indeed, let $x = (x_1, \ldots, x_{r+s}).$ Up to symmetries of $G$, we may assume that $x_i \leq k_{i-r} + 1$ for $r+1 \leq i \leq r+s$. 
Thus we have the distances \[d(u,x) = \sum_{i=1}^{r+s} (x_i-1), \, \, d(x,v)  = \sum_{i=1}^r (n_i - x_i) + \sum_{i=r+1}^{r+s} (k_{i-r} + 1 - x_i).\] 
Summing these distances gives $d$, so taking a shortest path from $u$ to $x$ followed by a shortest path from $x$ to $v$ gives a path $P$ of length $d$ from $u$ to $v$ which passes through $x$.  
Since $P$ is a shortest path from $u$ to $v$, $P$ is an isometric subgraph of $G$. Since $d$ is odd, it is not possible for $x$ to be equidistant from $u$ and $v$. Note also that $d(u,x), d(v,x) < d$. Therefore $(u,x,v)$, $(u,v,x)$, and $(v,u,x)$ are not 3-APs. Since this holds for every $x$, this coloring is rainbow 3-AP free. Thus $\aw(G,3) \geq 4$. Since $G$ is a graph product, we know that $\aw(G,3) \leq 4$, so $\aw(G,3) = 4$, as desired.
\end{proof}

\begin{figure}[h!]
    \centering

\begin{tikzpicture}[scale = 0.8]

\draw (0,0) -- (8,0);
\draw (1.6,-1) -- (9.6, -1);
\draw (-1.25,-2) -- (6.75, -2);
\draw (0.35,-3) -- (8.35, -3);

\draw (0,-4) -- (8,-4);
\draw (1.6,-5) -- (9.6, -5);
\draw (-1.25,-6) -- (6.75, -6);
\draw (0.35,-7) -- (8.35, -7);

\draw (0,0) -- (0,-4); 
\draw (1.6,-1) -- (1.6,-5);
\draw (-1.25,-2) -- (-1.25,-6); 
\draw (0.35,-3) -- (0.35,-7);

\draw (-1.25,-2) -- (0,0) -- (1.6,-1) -- (0.35, -3) -- cycle;

\filldraw[fill = white] (0,0) circle (0.3 cm);
\filldraw[pattern = horizontal lines, pattern color = forest] (0,0) circle (0.3 cm);
\filldraw[fill = white] (1.6,-1) circle (0.3 cm);
\filldraw[pattern = crosshatch, pattern color = red] (1.6,-1) circle (0.3 cm);
\filldraw[fill = white] (-1.25,-2) circle (0.3 cm);
\filldraw[pattern = crosshatch, pattern color = red] (-1.25,-2) circle (0.3 cm);
\filldraw[fill = white] (0.35,-3) circle (0.3 cm);
\filldraw[pattern = crosshatch, pattern color = red] (0.35,-3) circle (0.3 cm);

\draw (-1.25,-6) -- (0,-4) -- (1.6,-5) -- (0.35, -7) -- cycle; 
\filldraw[fill = white] (0,-4) circle (0.3 cm);
\filldraw[pattern = crosshatch, pattern color = red] (0,-4) circle (0.3 cm);
\filldraw[fill = white] (1.6,-5) circle (0.3 cm);
\filldraw[pattern = crosshatch, pattern color = red] (1.6,-5) circle (0.3 cm);
\filldraw[fill = white] (-1.25,-6) circle (0.3 cm);
\filldraw[pattern = crosshatch, pattern color = red] (-1.25,-6) circle (0.3 cm);
\filldraw[fill = white] (0.35,-7) circle (0.3 cm);
\filldraw[pattern = crosshatch, pattern color = red] (0.35,-7) circle (0.3 cm);

\draw (4,0) -- (4,-4); 
\draw (5.6,-1) -- (5.6,-5);
\draw (2.75,-2) -- (2.75,-6); 
\draw (4.35,-3) -- (4.35,-7);

\draw (2.75,-2) -- (4,0) -- (5.6,-1) -- (4.35, -3) -- cycle;

\filldraw[fill = white] (4,0) circle (0.3 cm);
\filldraw[pattern = crosshatch, pattern color = red] (4,0) circle (0.3 cm);
\filldraw[fill = white] (5.6,-1) circle (0.3 cm);
\filldraw[pattern = crosshatch, pattern color = red] (5.6,-1) circle (0.3 cm);
\filldraw[fill = white] (2.75,-2) circle (0.3 cm);
\filldraw[pattern = crosshatch, pattern color = red] (2.75,-2) circle (0.3 cm);
\filldraw[fill = white] (4.35,-3) circle (0.3 cm);
\filldraw[pattern = crosshatch, pattern color = red] (4.35,-3) circle (0.3 cm);

\draw (2.75,-6) -- (4,-4) -- (5.6,-5) -- (4.35, -7) -- cycle; 
\filldraw[fill = white] (4,-4) circle (0.3 cm);
\filldraw[pattern = crosshatch, pattern color = red] (4,-4) circle (0.3 cm);
\filldraw[fill = white] (5.6,-5) circle (0.3 cm);
\filldraw[pattern = crosshatch, pattern color = red] (5.6,-5) circle (0.3 cm);
\filldraw[fill = white] (2.75,-6) circle (0.3 cm);
\filldraw[pattern = crosshatch, pattern color = red] (2.75,-6) circle (0.3 cm);
\filldraw[fill = white] (4.35,-7) circle (0.3 cm);
\filldraw[pattern = crosshatch, pattern color = red] (4.35,-7) circle (0.3 cm);

\draw (8,0) -- (8,-4); 
\draw (9.6,-1) -- (9.6,-5);
\draw (6.75,-2) -- (6.75,-6); 
\draw (8.35,-3) -- (8.35,-7);

\draw (6.75,-2) -- (8,0) -- (9.6,-1) -- (8.35, -3) -- cycle;

\filldraw[fill = white] (8,0) circle (0.3 cm);
\filldraw[pattern = crosshatch, pattern color = red] (8,0) circle (0.3 cm);
\filldraw[fill = white] (9.6,-1) circle (0.3 cm);
\filldraw[pattern = crosshatch, pattern color = red] (9.6,-1) circle (0.3 cm);
\filldraw[fill = white] (6.75,-2) circle (0.3 cm);
\filldraw[pattern = crosshatch, pattern color = red] (6.75,-2) circle (0.3 cm);
\filldraw[fill = white] (8.35,-3) circle (0.3 cm);
\filldraw[pattern = crosshatch, pattern color = red] (8.35,-3) circle (0.3 cm);

\draw (6.75,-6) -- (8,-4) -- (9.6,-5) -- (8.35, -7) -- cycle; 
\filldraw[fill = white] (8,-4) circle (0.3 cm);
\filldraw[pattern = crosshatch, pattern color = red] (8,-4) circle (0.3 cm);
\filldraw[fill = white] (9.6,-5) circle (0.3 cm);
\filldraw[pattern = crosshatch, pattern color = red] (9.6,-5) circle (0.3 cm);
\filldraw[fill = white] (6.75,-6) circle (0.3 cm);
\filldraw[pattern = crosshatch, pattern color = red] (6.75,-6) circle (0.3 cm);
\filldraw[fill = white] (8.35,-7) circle (0.3 cm);
\filldraw[pattern = vertical lines, pattern color = blue] (8.35,-7) circle (0.3 cm);
\end{tikzpicture}

    \caption{The coloring of Lemma~\ref{lem:oddpathcycles4} for the graph $G = P_2 \square P_3 \square C_4$. Note that $\diam(G) = 1 + 2 + 2 = 5$.}
    \label{fig:odddiam}
\end{figure}
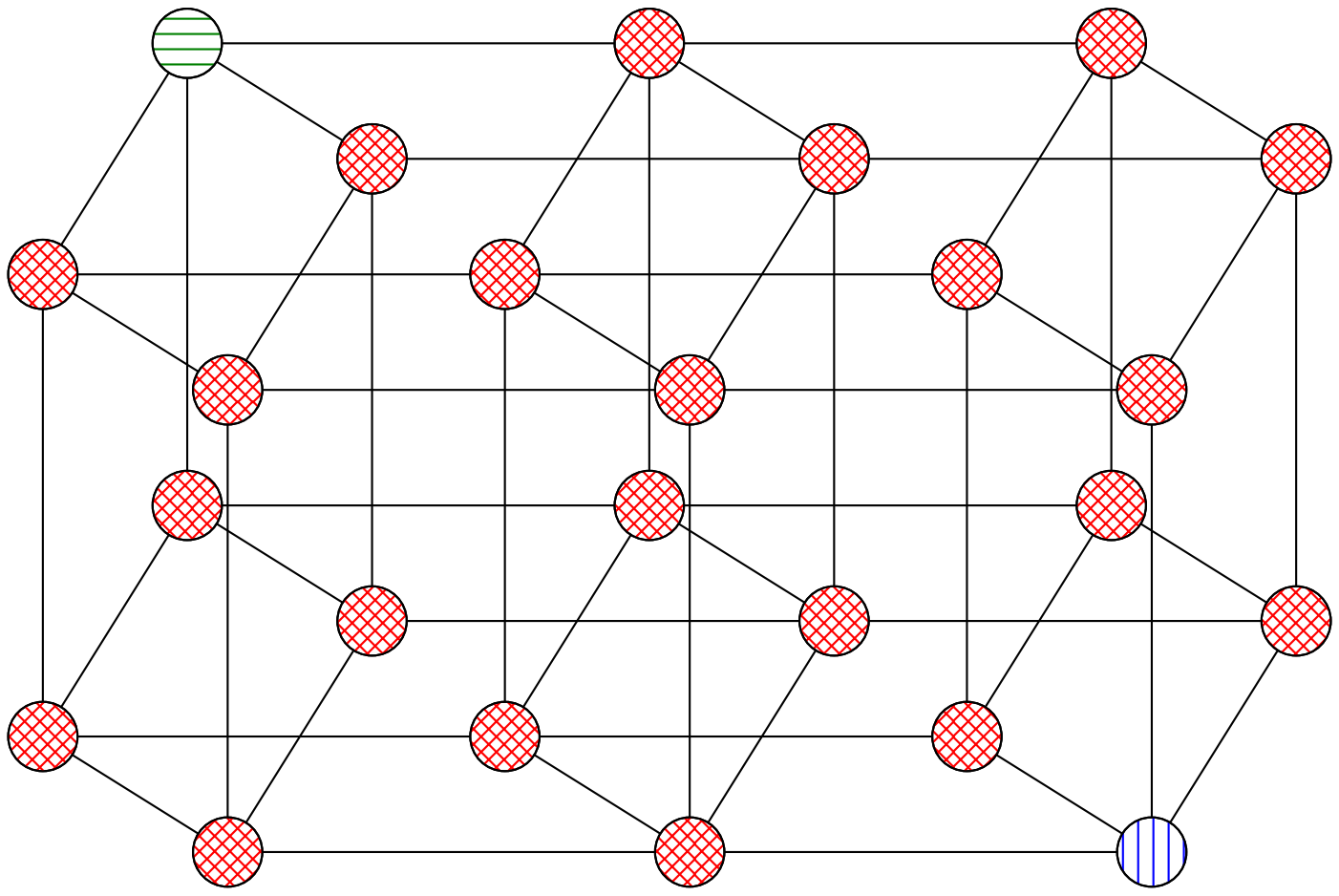

\begin{figure}[h!]
    \centering

\begin{center}

\begin{tikzpicture}[scale = 0.8]

\draw (0,0) -- (9,1.5);
\draw (1,-1) -- (10,0.5);
\draw (2,-2) -- (11,-0.5);
\draw (3,-3) -- (12,-1.5);

\draw (0,0) -- (3,-3);
\draw (3,0.5) -- (6,-2.5);
\draw (6,1) -- (9,-2);
\draw (9,1.5) -- (12,-1.5);

\draw (0,-2) -- (9,-0.5);
\draw (1,-3) -- (10,-1.5);
\draw (2,-4) -- (11,-2.5);
\draw (3,-5) -- (12,-3.5);

\draw (0,-2) -- (3,-5);
\draw (3,-1.5) -- (6,-4.5);
\draw (6,-1) -- (9,-4);
\draw (9,-0.5) -- (12,-3.5);

\draw (0,0) -- (0,-3);
\draw (1,-1) -- (1,-4);
\draw (2,-2) -- (2,-5);
\draw (3,-3) -- (3,-5.75);

\draw (3,0.5) -- (3,-2.5);
\draw (4,-0.5) -- (4,-3.5);
\draw (5,-1.5) -- (5,-4.5);
\draw (6,-2.5) -- (6,-5.25);

\draw (6,1) -- (6,-2);
\draw (7,0) -- (7,-3);
\draw (8,-1) -- (8,-4);
\draw (9,-2) -- (9,-4.75);

\draw (9,1.5) -- (9,-1.5);
\draw (10,0.5) -- (10,-2.5);
\draw (11,-0.5) -- (11,-3.5);
\draw (12,-1.5) -- (12,-4.25);

\draw (0,-7) -- (9,-5.5);
\draw (1,-8) -- (10,-6.5);
\draw (2,-9) -- (11,-7.5);
\draw (3,-10) -- (12,-8.5);

\draw (0,-7) -- (3,-10);
\draw (3,-6.5) -- (6,-9.5);
\draw (6,-6) -- (9,-9);
\draw (9,-5.5) -- (12,-8.5);

\draw (0,-9) -- (9,-7.5);
\draw (1,-10) -- (10,-8.5);
\draw (2,-11) -- (11,-9.5);
\draw (3,-12) -- (12,-10.5);

\draw (0,-9) -- (3,-12);
\draw (3,-8.5) -- (6,-11.5);
\draw (6,-8) -- (9,-11);
\draw (9,-7.5) -- (12,-10.5);

\draw (0,-9) -- (0,-6);
\draw (1,-10) -- (1,-7);
\draw (2,-11) -- (2,-8);
\draw (3,-12) -- (3,-9);

\draw (3,-8.5) -- (3,-6);
\draw (4,-9.5) -- (4,-6.5);
\draw (5,-10.5) -- (5,-7.5);
\draw (6,-11.5) -- (6,-8.5);

\draw (6,-8) -- (6,-5.5);
\draw (7,-9) -- (7,-6);
\draw (8,-10) -- (8,-7);
\draw (9,-11) -- (9,-8);

\draw (9,-7.5) -- (9,-5);
\draw (10,-8.5) -- (10,-5.5);
\draw (11,-9.5) -- (11,-6.5);
\draw (12,-10.5) -- (12,-7.5);

\filldraw[fill = white] (0,0) circle (0.3 cm);
\filldraw[pattern = horizontal lines, pattern color = forest] (0,0) circle (0.3 cm);
\filldraw[fill = white] (1,-1) circle (0.3 cm);
\filldraw[pattern = crosshatch, pattern color = red] (1,-1) circle (0.3 cm);

\filldraw[fill = white] (2,-2) circle (0.3 cm);
\filldraw[pattern = crosshatch, pattern color = red] (2,-2) circle (0.3 cm);

\filldraw[fill = white] (3,-3) circle (0.3 cm);
\filldraw[pattern = crosshatch, pattern color = red] (3,-3) circle (0.3 cm);

\filldraw[fill = white] (3,0.5) circle (0.3 cm);
\filldraw[pattern = crosshatch, pattern color = red] (3,0.5) circle (0.3 cm);
\filldraw[fill = white] (4,-0.5) circle (0.3 cm);
\filldraw[pattern = crosshatch, pattern color = red] (4,-0.5) circle (0.3 cm);

\filldraw[fill = white] (5,-1.5) circle (0.3 cm);
\filldraw[pattern = crosshatch, pattern color = red] (5,-1.5) circle (0.3 cm);

\filldraw[fill = white] (6,-2.5) circle (0.3 cm);
\filldraw[pattern = crosshatch, pattern color = red] (6,-2.5) circle (0.3 cm);

\filldraw[fill = white] (6,1) circle (0.3 cm);
\filldraw[pattern = crosshatch, pattern color = red] (6,1) circle (0.3 cm);
\filldraw[fill = white] (7,0) circle (0.3 cm);
\filldraw[pattern = crosshatch, pattern color = red] (7,0) circle (0.3 cm);

\filldraw[fill = white] (8,-1) circle (0.3 cm);
\filldraw[pattern = crosshatch, pattern color = red] (8,-1) circle (0.3 cm);

\filldraw[fill = white] (9,-2) circle (0.3 cm);
\filldraw[pattern = crosshatch, pattern color = red] (9,-2) circle (0.3 cm);

\filldraw[fill = white] (9,1.5) circle (0.3 cm);
\filldraw[pattern = crosshatch, pattern color = red] (9,1.5) circle (0.3 cm);
\filldraw[fill = white] (10,0.5) circle (0.3 cm);
\filldraw[pattern = crosshatch, pattern color = red] (10,0.5) circle (0.3 cm);

\filldraw[fill = white] (11,-0.5) circle (0.3 cm);
\filldraw[pattern = crosshatch, pattern color = red] (11,-0.5) circle (0.3 cm);

\filldraw[fill = white] (12,-1.5) circle (0.3 cm);
\filldraw[pattern = crosshatch, pattern color = red] (12,-1.5) circle (0.3 cm);

\filldraw[fill = white] (0,-2) circle (0.3 cm);
\filldraw[pattern = crosshatch, pattern color = red] (0,-2) circle (0.3 cm);
\filldraw[fill = white] (1,-3) circle (0.3 cm);
\filldraw[pattern = crosshatch, pattern color = red] (1,-3) circle (0.3 cm);

\filldraw[fill = white] (2,-4) circle (0.3 cm);
\filldraw[pattern = crosshatch, pattern color = red] (2,-4) circle (0.3 cm);

\filldraw[fill = white] (3,-5) circle (0.3 cm);
\filldraw[pattern = crosshatch, pattern color = red] (3,-5) circle (0.3 cm);

\filldraw[fill = white] (3,-1.5) circle (0.3 cm);
\filldraw[pattern = crosshatch, pattern color = red] (3,-1.5) circle (0.3 cm);
\filldraw[fill = white] (4,-2.5) circle (0.3 cm);
\filldraw[pattern = crosshatch, pattern color = red] (4,-2.5) circle (0.3 cm);

\filldraw[fill = white] (5,-3.5) circle (0.3 cm);
\filldraw[pattern = crosshatch, pattern color = red] (5,-3.5) circle (0.3 cm);

\filldraw[fill = white] (6,-4.5) circle (0.3 cm);
\filldraw[pattern = crosshatch, pattern color = red] (6,-4.5) circle (0.3 cm);

\filldraw[fill = white] (6,-1) circle (0.3 cm);
\filldraw[pattern = crosshatch, pattern color = red] (6,-1) circle (0.3 cm);
\filldraw[fill = white] (7,-2) circle (0.3 cm);
\filldraw[pattern = crosshatch, pattern color = red] (7,-2) circle (0.3 cm);

\filldraw[fill = white] (8,-3) circle (0.3 cm);
\filldraw[pattern = crosshatch, pattern color = red] (8,-3) circle (0.3 cm);

\filldraw[fill = white] (9,-4) circle (0.3 cm);
\filldraw[pattern = crosshatch, pattern color = red] (9,-4) circle (0.3 cm);

\filldraw[fill = white] (9,-0.5) circle (0.3 cm);
\filldraw[pattern = crosshatch, pattern color = red] (9,-0.5) circle (0.3 cm);
\filldraw[fill = white] (10,-1.5) circle (0.3 cm);
\filldraw[pattern = crosshatch, pattern color = red] (10,-1.5) circle (0.3 cm);

\filldraw[fill = white] (11,-2.5) circle (0.3 cm);
\filldraw[pattern = crosshatch, pattern color = red] (11,-2.5) circle (0.3 cm);

\filldraw[fill = white] (12,-3.5) circle (0.3 cm);
\filldraw[pattern = crosshatch, pattern color = red] (12,-3.5) circle (0.3 cm);

\filldraw[fill = white] (0,-7) circle (0.3 cm);
\filldraw[pattern = crosshatch, pattern color = red] (0,-7) circle (0.3 cm);
\filldraw[fill = white] (1,-8) circle (0.3 cm);
\filldraw[pattern = crosshatch, pattern color = red] (1,-8) circle (0.3 cm);

\filldraw[fill = white] (2,-9) circle (0.3 cm);
\filldraw[pattern = crosshatch, pattern color = red] (2,-9) circle (0.3 cm);

\filldraw[fill = white] (3,-10) circle (0.3 cm);
\filldraw[pattern = crosshatch, pattern color = red] (3,-10) circle (0.3 cm);

\filldraw[fill = white] (3,-6.5) circle (0.3 cm);
\filldraw[pattern = crosshatch, pattern color = red] (3,-6.5) circle (0.3 cm);
\filldraw[fill = white] (4,-7.5) circle (0.3 cm);
\filldraw[pattern = crosshatch, pattern color = red] (4,-7.5) circle (0.3 cm);

\filldraw[fill = white] (5,-8.5) circle (0.3 cm);
\filldraw[pattern = crosshatch, pattern color = red] (5,-8.5) circle (0.3 cm);

\filldraw[fill = white] (6,-9.5) circle (0.3 cm);
\filldraw[pattern = crosshatch, pattern color = red] (6,-9.5) circle (0.3 cm);

\filldraw[fill = white] (6,-6) circle (0.3 cm);
\filldraw[pattern = crosshatch, pattern color = red] (6,-6) circle (0.3 cm);
\filldraw[fill = white] (7,-7) circle (0.3 cm);
\filldraw[pattern = crosshatch, pattern color = red] (7,-7) circle (0.3 cm);

\filldraw[fill = white] (8,-8) circle (0.3 cm);
\filldraw[pattern = crosshatch, pattern color = red] (8,-8) circle (0.3 cm);

\filldraw[fill = white] (9,-9) circle (0.3 cm);
\filldraw[pattern = crosshatch, pattern color = red] (9,-9) circle (0.3 cm);

\filldraw[fill = white] (9,-5.5) circle (0.3 cm);
\filldraw[pattern = crosshatch, pattern color = red] (9,-5.5) circle (0.3 cm);
\filldraw[fill = white] (10,-6.5) circle (0.3 cm);
\filldraw[pattern = crosshatch, pattern color = red] (10,-6.5) circle (0.3 cm);

\filldraw[fill = white] (11,-7.5) circle (0.3 cm);
\filldraw[pattern = crosshatch, pattern color = red] (11,-7.5) circle (0.3 cm);

\filldraw[fill = white] (12,-8.5) circle (0.3 cm);
\filldraw[pattern = vertical lines, pattern color = blue] (12,-8.5) circle (0.3 cm);

\filldraw[fill = white] (0,-9) circle (0.3 cm);
\filldraw[pattern = crosshatch, pattern color = red] (0,-9) circle (0.3 cm);
\filldraw[fill = white] (1,-10) circle (0.3 cm);
\filldraw[pattern = crosshatch, pattern color = red] (1,-10) circle (0.3 cm);

\filldraw[fill = white] (2,-11) circle (0.3 cm);
\filldraw[pattern = crosshatch, pattern color = red] (2,-11) circle (0.3 cm);

\filldraw[fill = white] (3,-12) circle (0.3 cm);
\filldraw[pattern = crosshatch, pattern color = red] (3,-12) circle (0.3 cm);

\filldraw[fill = white] (3,-8.5) circle (0.3 cm);
\filldraw[pattern = crosshatch, pattern color = red] (3,-8.5) circle (0.3 cm);
\filldraw[fill = white] (4,-9.5) circle (0.3 cm);
\filldraw[pattern = crosshatch, pattern color = red] (4,-9.5) circle (0.3 cm);

\filldraw[fill = white] (5,-10.5) circle (0.3 cm);
\filldraw[pattern = crosshatch, pattern color = red] (5,-10.5) circle (0.3 cm);

\filldraw[fill = white] (6,-11.5) circle (0.3 cm);
\filldraw[pattern = crosshatch, pattern color = red] (6,-11.5) circle (0.3 cm);

\filldraw[fill = white] (6,-8) circle (0.3 cm);
\filldraw[pattern = crosshatch, pattern color = red] (6,-8) circle (0.3 cm);
\filldraw[fill = white] (7,-9) circle (0.3 cm);
\filldraw[pattern = crosshatch, pattern color = red] (7,-9) circle (0.3 cm);

\filldraw[fill = white] (8,-10) circle (0.3 cm);
\filldraw[pattern = crosshatch, pattern color = red] (8,-10) circle (0.3 cm);

\filldraw[fill = white] (9,-11) circle (0.3 cm);
\filldraw[pattern = vertical lines, pattern color = blue] (9,-11) circle (0.3 cm);

\filldraw[fill = white] (9,-7.5) circle (0.3 cm);
\filldraw[pattern = crosshatch, pattern color = red] (9,-7.5) circle (0.3 cm);
\filldraw[fill = white] (10,-8.5) circle (0.3 cm);
\filldraw[pattern = crosshatch, pattern color = red] (10,-8.5) circle (0.3 cm);

\filldraw[fill = white] (11,-9.5) circle (0.3 cm);
\filldraw[pattern = vertical lines, pattern color = blue] (11,-9.5) circle (0.3 cm);

\filldraw[fill = white] (12,-10.5) circle (0.3 cm);
\filldraw[pattern = crosshatch, pattern color = red] (12,-10.5) circle (0.3 cm);

\filldraw (0, -4) circle (0.075 cm);
\filldraw (0, -4.5) circle (0.075 cm);
\filldraw (0, -5) circle (0.075 cm);

\filldraw (12, -5.5) circle (0.075 cm);
\filldraw (12, -6) circle (0.075 cm);
\filldraw (12, -6.5) circle (0.075 cm);

\end{tikzpicture}

\end{center}

    \caption{The coloring of Lemma~\ref{lem:evendiam} for the graph $G = P_4 \square P_4 \square P_n$ (with $n \geq 4$ chosen so that $\diam(G)$ is even).}
    \label{fig:big grid coloring}
\end{figure}
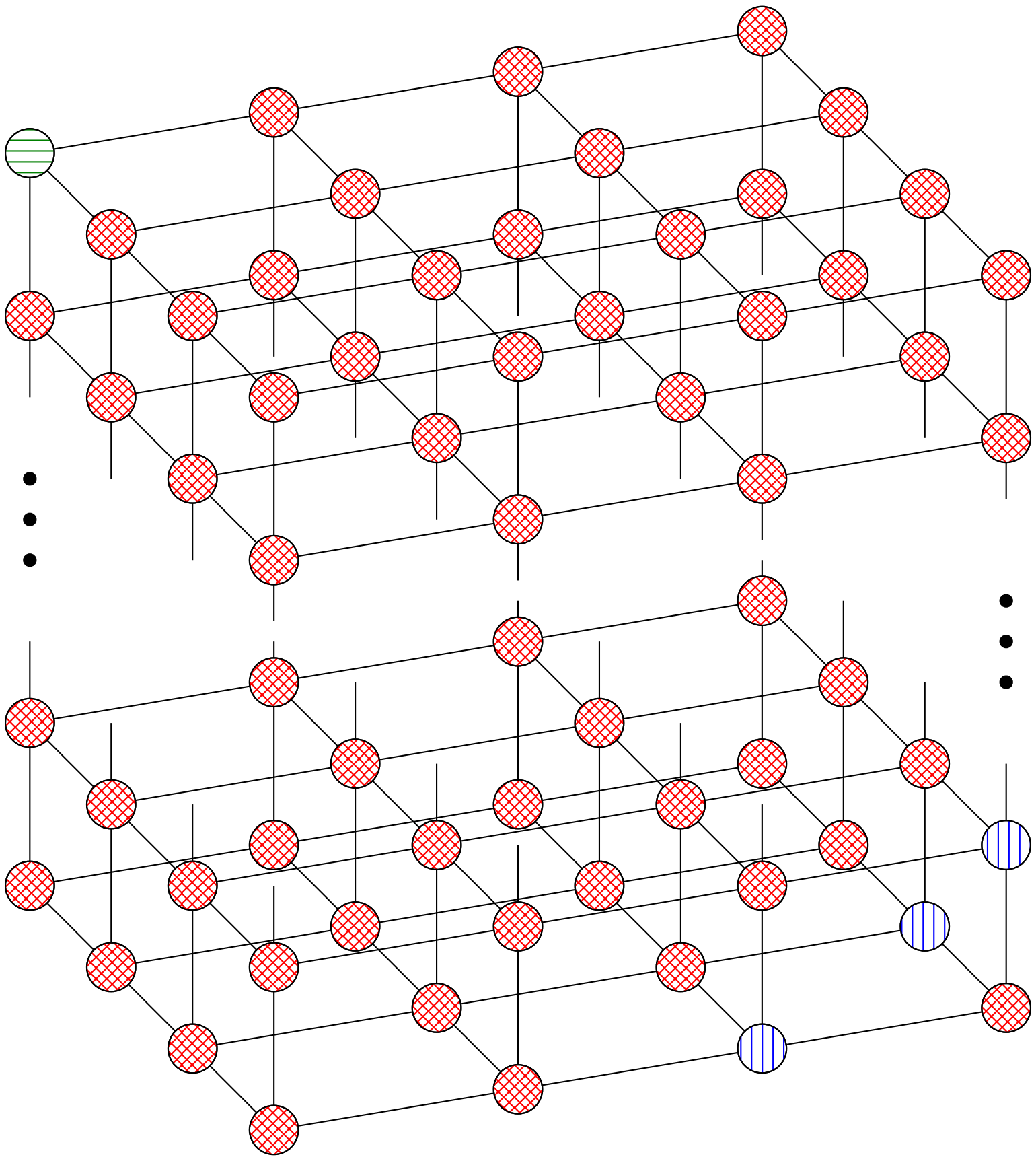

\begin{lemma}\label{lem:evendiam}
Let $r \geq 2$ and $n_i \geq 4$ for all $1 \leq i \leq r$. Then $G = P_{n_1} \square \cdots \square P_{n_r}$ has $\aw(G, 3) = 4$.
\end{lemma}

\begin{proof}
If $\diam(G)$ is odd, then we can immediately conclude that $\aw(G,3) = 4$ by Lemma~\ref{lem:oddpathcycles4}. Thus, assume $\diam(G)$ is even. We define an exact 3-coloring of $G$. Let $u = (1,1, \dots, 1)$ and, for each $1 \leq i \leq r$, let $v_i$ be the vertex with $i^{th}$ coordinate $n_i - 1$ and $j^{th}$ coordinate $n_j$ for each $j \neq i$ with $1 \leq j \leq r$. We define $c: V(G) \rightarrow \{\text{red, blue, green}\}$ by 
\[c(x) = \left\{ \begin{array}{ll} \text{blue} & \text{if $x=u$},\\
        \text{green} & \text{if $x=v_i$ for some $1 \leq i \leq r$},\\
        \text{red} & \text{else}. \end{array}\right.\]

See Figure~\ref{fig:big grid coloring} for an illustration of coloring $c$.
We claim that $c$ is rainbow 3-AP free. Note first that for all $1 \leq i \leq r$, we have
\[d(u,v_i) = (n_i - 2) + \sum_{j \neq i} (n_j - 1) = \sum_{j = 1}^r (n_j - 1) - 1.\]
For any $x = (x_1, x_2, \dots, x_r)$, we have 
\[d(u,x) = \sum_{j=1}^r (x_j - 1),\]
so in particular, $x$ has distance $\displaystyle \sum_{j = 1}^r (n_j - 1) - 1$ from $u$ if and only if $s-1$ of its coordinates have $x_j = n_j$ and exactly one has $x_j = n_j - 1$. Thus, $\{v_i: 1 \leq i \leq r\}$ is precisely the set of vertices at distance $\displaystyle \sum_{j = 1}^r (n_j - 1) - 1$ from $u$. Next, we fix $v_i$ and consider $d(v_i,x)$. We have 
\[d(v_i,x) = |(n_i - 1) - x_i| + \sum_{j \neq i} (n_j - x_j).\]
Note that 
\[\sum_{j \neq i} (n_j - x_j) \leq \sum_{j \neq i} (n_j - 1),\]
with equality if and only if $x_j = 1$ for every $j \neq i$. If $x_i \leq n_i - 1$, then $|(n_i - 1) - x_i| = n_i - 1 - x_i \leq n_i - 2$, with equality if and only if $x_i = 1$. If $x_i = n_i$, then $|(n_i - 1) - x_i| = |-1| = 1$. Now, because $n_i \geq 4$, we have $1 < n_i - 2$. Thus, we conclude that 
\[d(v_i,x) \leq (n_i - 2) + \sum_{j \neq i} (n_j - 1),\]
with equality if and only if $x = (1,1,\dots,1) = u$. We conclude that $u$ is the unique vertex at distance $\displaystyle \sum_{j = 1}^r (n_j - 1) - 1$ from $v_i$. 

Now, we consider sets of three vertices in $G$ which receive three distinct colors. Any such set looks like $\{u,v_i,x\}$ for some $v_i$ and some $x \not\in \{u\} \cup \{v_i: 1 \leq i \leq r\}$. By the above work, we have $d(u,x) \neq d(u,v_i)$ and $d(v_i,x) \neq d(u,v_i)$. Thus, $(u,v_i,x)$ and $(v_i,u,x)$ are not rainbow 3-APs. We now consider $(u,x,v_i)$. If $x_i \neq n_i$ then, due to the structure of $G$, there exists a shortest path $P$ between $u$ and $v_i$ which passes through $x$. Since $P$ is a shortest path, it is an isometric subgraph of $G$. $P$ has length 
\[d(u,v_i) = \sum_{j = 1}^r (n_j - 1) - 1 = \diam(G) - 1.\]
Since $\diam(G)$ is even, $P$ has odd length, and thus it is impossible for $x$ to be equidistant from $u$ and $v_i$. If $x_i = n_i$, then there is not a shortest path between $u$ and $v_i$ which passes through $x$. However, define $x'$ to be the vertex with $j^{th}$ coordinate $x_j$ for $j \neq i$ and $i^{th}$ coordinate $n_i - 1$. Then there exists a shortest path $P$ between $u$ and $v_i$ which passes through $x'$. By the above argument, $x'$ is not equidistant from $u$ and $v_i$. Observe that 
\[d(u,x) = d(u,x') + 1 \text{ and } d(v_i,x) = d(v_i,x') + 1,\]
so the fact that $d(u,x') \neq d(v_i,x')$ implies that $d(u,x) \neq d(v_i,x)$. 

Thus, regardless of the position of $x$, none of $(u,v_i,x), (v_i,u,x), (u,x,v_i)$ are rainbow 3-APs. We conclude that $c$ is a rainbow 3-AP free exact 3-coloring of $G$, so $\aw(G,3) \geq 4$. Since $G$ is a graph product, we know that $\aw(G,3) \leq 4$, so $\aw(G,3) = 4$, as desired.
\end{proof}

\section{Characterization for Path Products}\label{sec: path products}

The tools introduced in Section~\ref{sec:tools} will allow us to conclude that many layers in rainbow 3-AP-free product graphs $G$ are monochromatic (say red). 
This is useful because, if non-red vertices $x,y$ appear in $G$ (say with $c(x) = \text{green}$ and $c(y) = \text{blue}$), then any 3-AP containing $x$, $y$, and a vertex $z$ from a monochromatic red layer is automatically a rainbow 3-AP. 
Thus, if $G$ admits a rainbow 3-AP-free exact 3-coloring with dominating color red, we will be able to make strong inferences about the positions of green and blue vertices. 
The following technical lemma formalizes this idea and will be our main tool in arguing that certain path products do not admit rainbow 3-AP-free exact 3-colorings. As it will also be useful for products involving cycles, we allow one of the graphs in the product to be a cycle instead of a path.

\begin{lemma}\label{lem: blue and green antipodes v2}
Fix integers $r \geq 2$, $n_1 \geq 3$ and  $n_2, \dots, n_r \geq 2$. Set $H = P_{n_2} \square P_{n_3} \square \dots\square P_{n_{r-1}} \square H_{n_r}$, where $H_{n_r} \in \{P_{n_r}, C_{2n_r}\}$, and let $G = P_{n_1} \square H$. Suppose that there exists a rainbow 3-AP-free exact $r$-coloring $c$ of $G$ with $r \geq 3$. By Proposition~\ref{prop:dominating}, a dominating color appears in each copy $H_i$ of $H$, which we will call red. Suppose $a,b$ are fixed integers with $1 \leq a$, $2\leq b$, and $a+b \leq m_1$ and the following hold:

\begin{enumerate}
\item $|c(V(H_a))| = 2$, say $c(V(H_a)) = \{\text{red}, \text{green}\}$;
\item $|c(V(H_{a+b}))| = 2$ and $c(V(H_a)) \neq c(V(H_{a+b}))$, say $c(V(H_{a+b})) = \{\text{red}, \text{blue}\}$;
\item $|c(V(H_{a+1}))| = 1 = |c(V(H_{a+b-1})))|$ (so both $H_{a+1}$ and $H_{a+b - 1}$ are monochromatic red);
\end{enumerate}
then $V(H_a)$ contains a unique vertex $x$ with $c(x) = \text{green}$ and $V(H_{a+b})$ contains a unique vertex $y$ with $c(y) = \text{blue}$. Moreover,
\[d(x,y) = \diam\left(G\left[ \bigcup_{k=0}^b V(H_{a+k})\right]\right).\]

\end{lemma}
    
\begin{proof}
By hypothesis, there exist some vertices $x \in V(H_a)$ and $y \in V(H_{a+b})$ with $c(x) = \text{green}$ and $c(y) = \text{blue}$. Say 
\[x = (a, x_2, \dots, x_r) \text{ and } y = (a+b, y_2, \dots , y_r).\]
We claim that for every $2 \leq k < r$, we have $|x_k - y_k| = n_k - 1$. 
Suppose, for the sake of contradiction, that for some index $k \geq 2,$ $k \neq r$, we have $|x_k - y_k| < n_k - 1$. 
Up to the symmetries of $G$, we may assume $x_k \leq y_k$. 
Thus, either $x_k > 1$ or $y_k < n_k$. 
If $y_k < n_k$, then we define $y'$ to be the vertex with first coordinate $a+b - 1$, $k^{th}$ coordinate $y_k + 1$, and whose $i^{th}$ coordinate is $y_i$ for every $i \not\in\{1,k\}$. Defining $y'$ by subtracting $1$ from the first coordinate and adding one to the $k^{th}$ coordinate gives $d(x,y') = d(x,y)-1+1 = d(x,y).$

So, $(y,x,y')$ is a 3-AP in $G$. By assumption, $c(x) = \text{green}, c(y) = \text{blue}$, and $H_{a+b - 1}$ is monochromatic red, so $c(y') = \text{red}$. Thus, $(y,x,y')$ is a rainbow 3-AP, a contradiction. Similarly, if $x_k > 1$, we can define $x'$ to be the vertex with first coordinate $a + 1$, $k^{th}$ coordinate $x_k - 1$, and $i^{th}$ coordinate equal to $x_i$ for every $i \not\in\{1,k\}$. Then, we have $d(x,y) = d(y,x')$, so that $(x,y,x')$ is a 3-AP in $G$, which is rainbow because $c(x) = \text{green}$, $c(y) = \text{blue}$, and $H_{a+1}$ is monochromatic red. 
Thus, to avoid a contradiction, we must have that $|x_i - y_i| = n_i - 1$ for every index $2 \leq i < r$, i.e., for every $2 \leq i < r, \{x_i,y_i\} = \{1,n_i\}$. 

Now consider when $i = r$.
If $H_{n_r} = P_{n_r}$, the same argument above applies to give $\{x_r, y_r\} = \{1, n_r\}$.
If $H_{n_r} = C_{2n_r}$, then, up to symmetry, we may assume $x_r = 1$. 
If $y_r \neq n_r+1$, say $y_r < n_r+1$, then we define $y' = (a+b-1, y_1, \dots, y_{r-1}, y_r+1)$. Then we have that $d(x,y') = d(x,y)$, which gives a rainbow $3$-AP $(y,x,y')$ because $y' \in V(H_{a+b-1})$ is red. 
Thus, we may assume $y_r = n_r+1$, so $|x_r-y_r| = \diam(H_{n_r})$ in either case.

This means
\[d(x,y) = b + \sum_{k=2}^{r-1} (n_k - 1) +\diam(H_{n_r}) = \diam\left(G\left[ \bigcup_{k=0}^b V(H_{a+k})\right]\right).\]
This implies that $x$ is the unique vertex in $V(H_a)$ with $c(x) = \text{green}$, since if a distinct vertex 
\[z = (a, z_2, \dots, z_r) \in V(H_a)\] 
has $c(z) = \text{green}$, then for some index $i \geq 2$, we have $z_i \neq x_i$ and the argument above shows that we can find a rainbow 3-AP in $G$ containing $y$ and $z$. 
Thus, no green vertex $z \neq x$ exists in $V(H_a)$, and similarly, no blue vertex $w \neq y$ exists in $V(H_{a+b})$. 
\end{proof}

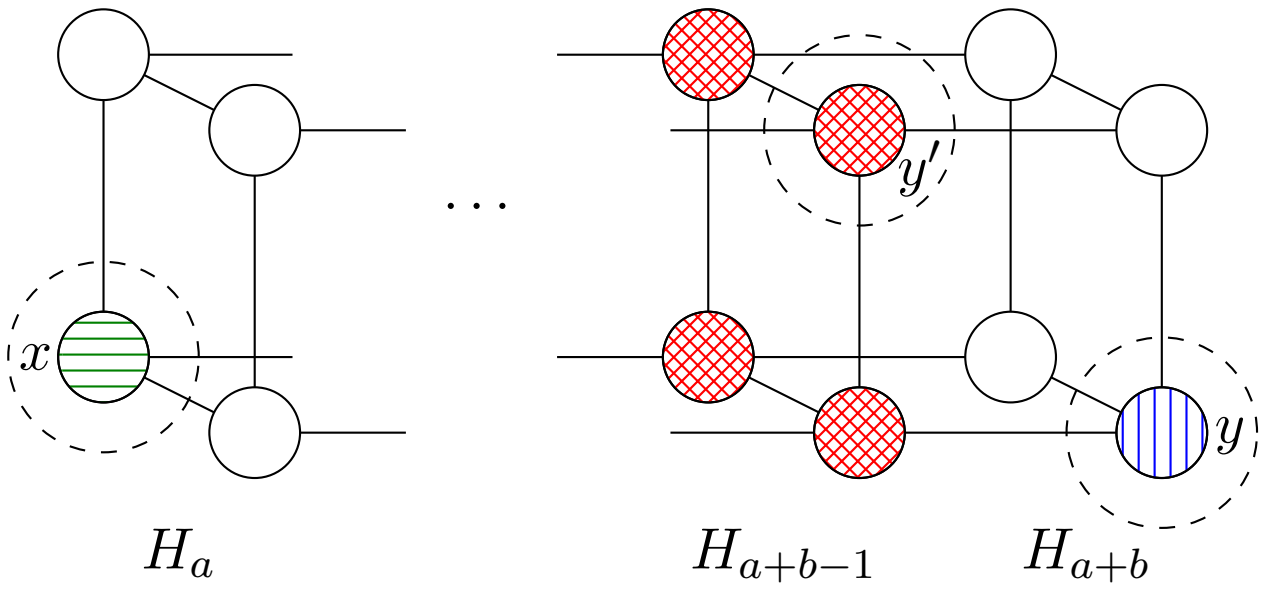
\begin{figure}[h!]
    \centering
    \begin{tikzpicture}

    \draw (0,0) -- (1.25,0);
    \draw (1,-0.5) -- (2,-0.5);
    \draw (0,2) -- (1.25,2);
    \draw (1,1.5) -- (2,1.5);

    \draw (4,0) -- (6,0);
    \draw (5,-0.5) -- (7,-0.5);
    \draw (4,2) -- (6,2);
    \draw (5,1.5) -- (7,1.5);

    \draw (4,0) -- (3,0);
    \draw (5,-0.5) -- (3.75,-0.5);
    \draw (4,2) -- (3,2);
    \draw (5,1.5) -- (3.75,1.5);

    \draw (0,0) -- (0,2) -- (1,1.5) -- (1,-0.5) -- cycle;
    \filldraw[fill = white] (0,0) circle (0.3 cm);
    \filldraw[pattern = horizontal lines, pattern color = forest] (0,0) circle (0.3 cm);
    \draw (-0.45,0) node{$x$};
    \filldraw[fill = white] (1,-0.5) circle (0.3 cm);
    \filldraw[fill = white] (0,2) circle (0.3 cm);
    \filldraw[fill = white] (1,1.5) circle (0.3 cm);
    \draw (0.5,-1) node[below]{$H_a$};

    \draw (4,0) -- (4,2) -- (5,1.5) -- (5,-0.5) -- cycle;
    \filldraw[fill = white] (4,0) circle (0.3 cm);
    \filldraw[pattern = crosshatch, pattern color = red] (4,0) circle (0.3 cm);
    \filldraw[fill = white] (5,-0.5) circle (0.3 cm);
    \filldraw[pattern = crosshatch, pattern color = red] (5,-0.5) circle (0.3 cm);
    \filldraw[fill = white] (4,2) circle (0.3 cm);
    \filldraw[pattern = crosshatch, pattern color = red] (4,2) circle (0.3 cm);
    \filldraw[fill = white] (5,1.5) circle (0.3 cm);
    \filldraw[pattern = crosshatch, pattern color = red] (5,1.5) circle (0.3 cm);
    \draw (5.4,1.25) node{$y'$};
    \draw (4.5,-1) node[below]{$H_{a+b-1}$};

    \draw (6,0) -- (6,2) -- (7,1.5) -- (7,-0.5) -- cycle;
    \filldraw[fill = white] (6,0) circle (0.3 cm);
    \filldraw[fill = white] (7,-0.5) circle (0.3 cm);
    \filldraw[pattern = vertical lines, pattern color = blue] (7,-0.5) circle (0.3 cm);
    \draw (7.45,-0.52) node{$y$};
    \filldraw[fill = white] (6,2) circle (0.3 cm);
    \filldraw[fill = white] (7,1.5) circle (0.3 cm);
    \draw (6.5,-1) node[below]{$H_{a+b}$};
    
    \draw (2.5, 1) node{$\dots$};

    \draw[dashed] (0,0) circle (0.63 cm);
    \draw[dashed] (7,-0.5) circle (0.63 cm);
    \draw[dashed] (5,1.5) circle (0.63 cm);

    \end{tikzpicture}
    \caption{An illustration of Lemma~\ref{lem: blue and green antipodes v2} in the case where $H = P_2 \square P_2$. If the green vertex $x$ in $H_a$ and the blue vertex in $y$ in $H_{a+b}$ do not have maximum distance in the above subgraph, then we can find a rainbow 3-AP by using $H_{a+b-1}$. To find this AP, we locate a vertex in $H_{a+b}$ farther from $x$ then $y$, and then take its ``clone'' in $H_{a+b-1}$.}
    \label{fig:Lemma 3 illustration}
\end{figure}

As a visual aid, the argument of Lemma~\ref{lem: blue and green antipodes v2} is illustrated in a special case in Figure~\ref{fig:Lemma 3 illustration}.

\begin{corollary}\label{cor:even diam p3}
   Let $r \geq 2$ and $n_i \geq 2$ for $2 \leq i \leq r$. Suppose $G = P_3 \square P_{n_2} \square P_{n_3} \square \cdots \square P_{n_r}$ has even diameter. Then $\aw(G,3) = 3.$
\end{corollary}
 
 \begin{proof}

    Let $H = P_{n_2}\square P_{n_3} \square \cdots \square P_{n_r}$ and $G = P_3 \square H$.
    Define $c: V(G) \to \{\textrm{red, blue, green}\}$ to be an exact $3$-coloring of $G$, and suppose, towards a contradiction, that $c$ is rainbow $3$-AP-free.  
    By Proposition~\ref{prop:dominating}, we have a dominating color, say red. By Lemma \ref{lem:neighbors}, $V(H_1) \cup V(H_2)$ and $V(H_2) \cup V(H_3)$ both use at most two colors.
    Since $c$ is an exact 3-coloring, we may assume that $V(H_1) \cup V(H_2)$ sees only red and green and $V(H_2) \cup V(H_3)$ sees only red and blue.
    In particular, $H_2$ is all red, $H_1$ is red and green, and $H_3$ is red and blue. 
    
    By Lemma~\ref{lem: blue and green antipodes v2} with $a=1$ and $b=2$, we may assume that there is exactly one green vertex $x \in V(H_1)$, exactly one blue vertex $y \in V(H_3)$, and all other vertices are red. 
    Further, we may assume that the distance $d(x,y)$ is the diameter, which is even. 
    Thus, any shortest path from $x$ to $y$ has a red midpoint, which gives a rainbow $3$-AP. 
 \end{proof}

\begin{proposition}\label{prop:even diam p2}
Let $r \geq 2$ and $n_i \geq 2$ for $1 \leq i \leq r$, with $n_2 = 2$ and $n_1 = \max n_i$. Suppose $G = P_{n_1} \square P_{n_2} \square \cdots \square P_{n_r}$ has even diameter.  Then $\aw(G,3) = 3$.
\end{proposition}

\begin{proof}
Let $H = P_{n_2}\square P_{n_3} \square \cdots \square P_{n_r}$ and $G = P_{n_1} \square H$. Let $c: V(G) \rightarrow \{\text{red, blue, green}\}$ be an exact $3$-coloring of $G$. Suppose, for a contradiction, that $c$ is rainbow-free.
We proceed by induction on $n = n_1+n_2+ \cdots +n_r$.  
Note that if $n_1 = 2$, then $G$ is a hypercube and we are done by Theorem~\ref{thm:Q_n}, and if $n_1 = 3$, then we are done by Corollary~\ref{cor:even diam p3}. 
This gives base cases of $n = 2r, 2r+1$. 
Now we assume $n \geq 2r+2$, $n_1 \geq 4$, and that the theorem holds for all smaller products of $r$ paths of even diameter. 

Using the inductive hypothesis, we can apply Lemma~\ref{lem:generaloverlap} with 
$\ell = 2$ to give that
\[\bigcup_{j=3}^{n_1-2} V(H_j)\]
is monochromatic, if it is nonempty.
Without loss of generality, we assume that our dominating color, guaranteed by Proposition~\ref{prop:dominating}, is red.
We additionally have that $H_1\cup H_2$ receives exactly two colors under $c$ by Lemma~\ref{lem:neighbors}, as does $H_{n_1-1} \cup H_{n_1}$. 
Since red is our dominating color, we may assume that $H_1\cup H_2$ receives exactly red and green, and $H_{n_1-1} \cup H_{n_1}$ receives exactly red and blue. 

Observe that the subgraph induced on \[ \bigcup_{j=2}^{n_1-1} V(H_j)\] is an isometric copy of $P_{n_1-2}\square P_{n_2} \square \cdots \square P_{n_r}$, so it must receive at most two colors by the induction hypothesis. 
We may assume that it does not receive blue. 
Thus, we have that $H_{n_1-1}$ is monochromatic red, which implies that $H_{n_1}$ sees exactly red and blue. 
We handle two cases based on whether $H_2$ receives red and green or only red.

\medskip
\noindent\textit{Case 1:} $H_2$ is monochromatic red.

Then we must have that $H_1$ sees both red and green. 
Therefore we can apply Lemma~\ref{lem: blue and green antipodes v2} to obtain a unique green vertex $x$ and blue vertex $y$. 
Since the lemma gives that  $d(x,y)$ is the diameter of $G$, we may assume up to symmetry that $x = (1,1, \dots, 1)$ and $y = (n_1, n_2, \dots, n_s)$. 
Since the diameter is even, $x,y$ have a midpoint in $H_i$ for some $2 \leq i \leq n_1 -1$, which must be red. 
We conclude that $G$ contains a rainbow $3$-AP, a contradiction.

\medskip
\noindent\textit{Case 2:} $H_2$ sees both red and green.

Let $G'$ be $G$ with the layer  $H_1$ removed, which is an isometric subgraph of $G$. 
Now we can apply Lemma~\ref{lem: blue and green antipodes v2} to $G'$ to obtain a unique green vertex $x$ and blue vertex $y$.
Since Lemma~\ref{lem: blue and green antipodes v2} gives that  $d(x,y)$ is the diameter of $G'$, we may assume that the coordinates of $x$ and $y$ in $G$ are $x = (2,1,1, \dots, 1)$ and $y = (n_1, 2, n_3, \dots, n_r)$.

Now consider the vertex $x' = (1,2,1,\dots, 1)$. 
We have that $d(x,y) = d(x',y)$, so if $x'$ is red, then $(x, y, x')$ is a rainbow $3$-AP. 
Thus $x'$ must be green. 
However, $y' = (n_1-1, 1, n_3, \dots, n_r)$ is red because $H_{n_1-1}$ is monochromatic red, and $d(x',y) = d(x',y')$. 
Thus $(y,x',y')$ is a rainbow $3$-AP, a contradiction.
\end{proof}

Collecting the path results from Sections \ref{sec: paths 4} and \ref{sec: path products}, we obtain the following characterization theorem.

\PathThm*

\section{Characterization of Cycle Products}\label{sec: cycle products}

Using the results developed in Section~\ref{sec: path products}, we will be able to develop an understanding of products involving cycles. It is already known that for every connected graph $G$ with $|G| \geq 2$ and every integer $k \geq 1$, we have $\mathrm{aw}(G \square C_{2k+1},3) = 3$. Thus, we are solely concerned with products involving even cycles. The following simple lemma will be repeatedly useful.

\begin{lemma}\label{lem:g times path gives g times cycle}
Let $G$ be a connected graph with $|G| \geq 2$ and suppose $\mathrm{aw}(G \square P_{k+1},3) = 3$. Then $\mathrm{aw}(G \square C_{2k},3) = 3$.
\end{lemma}

\begin{proof}
For each $1 \leq i \leq 2k$, let $G_i \cong G$ be the subgraph of $G \square C_{2k}$ corresponding to vertex $i$ of $C_{2k}$. Suppose for the sake of contradiction that $c$ is a rainbow-free exact 3-coloring of $V(G \square C_{2k})$. By Proposition~\ref{prop:dominating}, there is some color which appears in every $G_i$. Without loss of generality, say this dominating color is red. If every $G_i$ is monochromatic red, then $c$ is not an exact 3-coloring, so some copy of $G_i$ receives two colors, say red and green, under $c$. Without loss of generality, $G_1$ receives red and green. Now set
\[A = \bigcup_{i=1}^{k + 1} V(G_i), B = \left(\bigcup_{i=k+1}^{2k} V(G_i)\right) \cup V(G_1).\]

Observe, the subgraph of $G \square C_{2k}$ induced on $A$ is an isometric copy of $G \square P_{k+1}$. (To see that the subgraph is isometric, note that vertices $1$ and $k+1$ have distance $k$ both in $P_{k+1}$ and in $C_{2k}$.) Thus, $|c(A)| \leq 2$ since we assume $\mathrm{aw}(G\square P_{k+1},3) = 3$. In particular, $c(A) = \{\text{red, green}\}$ since $V(G_1) \subset A$ receives red and green under $c$. But symmetrically, the subgraph of $G \square C_{2k}$ induced on $B$ is an isometric copy of $G \square P_{k+1}$, so $|c(B)| \leq 2$. Since $V(G_1) \subset B$, we must also have $c(B) = \{\text{red, green}\}$. But now we have $|c(A \cup B)| = 2$ and $A \cup B = V(G \square C_{2k})$, a contradiction to the assumption that $c$ is an exact 3-coloring.
\end{proof}

Our first goal is to understand the value of $\mathrm{aw}(R \square C_{2k},3)$ for all rectangular lattices $R$ (that is, all graphs $R = P_{n_1} \square P_{n_2} \square \cdots \square P_{n_r}$ with $n_i \geq 2$ for all $1 \leq i \leq r$). Let us note that, for some choices of $R$, we can immediately apply Lemma~\ref{lem:g times path gives g times cycle} and the results of Section~\ref{sec: path products} to conclude that $\mathrm{aw}(R \square C_{2k},3)=3$.

\begin{proposition}\label{prop:cycle times short lattice}
Fix integers $k$ and $n_1 \leq n_2 \leq \dots \leq n_r$, with $2 \leq k$ and $2 \leq n_i$ for $1 \leq i \leq r$. Let $R = P_{n_1} \square P_{n_2} \square \cdots \square P_{n_r}$. If $n_1 \in \{2,3\}$ and $\diam(R) + k$ is even, then $\mathrm{aw}(R \square C_{2k},3)= 3$.
\end{proposition}

\begin{proof}
Consider $R \square P_{k+1}$. Observe that $\diam(R \square P_{k+1}) =  \diam(R) + k$, so $\diam(R \square P_{k+1})$ is even. By Theorem~\ref{thm:path product characterization}, we have $\mathrm{aw}(R \square P_{k+1}, 3) = 3$ (since $n_1 \in \{2,3\}$), so by Lemma~\ref{lem:g times path gives g times cycle}, we have $\mathrm{aw}(R \square C_{2k},3) = 3$. \end{proof}

Of the graphs $R \square C_{2k}$ not covered by Proposition~\ref{prop:cycle times short lattice}, we distinguish two types: those for which $\diam(R) + k$ is odd are already addressed by Lemma~\ref{lem:oddpathcycles4}, so we focus on those for which $\diam(R) + k$ is even but all dimensions of $R$ are at least $4$. 

In Section~\ref{sec: path products}, we establish a rainbow-free exact 3-coloring of rectangular lattices whose dimensions are all at least $4$; however, the addition of an even cycle factor will prevent a similar coloring from working here. 
The following proposition gives that $\mathrm{aw}(R \square C_{2k},3) = 3$ whenever $\diam(R) + k$ is even.

\begin{proposition}\label{prop:lattice times cycle general}
Fix integers $k$ and $n_1 \leq n_2 \leq \dots \leq n_r$, with $2 \leq k$ and $2 \leq n_i$ for $1 \leq i \leq r$. If $\mathrm{aw}(P_{n_1} \square P_{n_2} \square \cdots \square P_{n_r} \square C_{2k},3) = 3$, then $\mathrm{aw}(P_{n_1 + 2} \square P_{n_2} \square \cdots \square P_{n_r} \square C_{2k},3) = 3$.
\end{proposition}

\begin{proof}
Let $G = P_{n_2} \square \cdots \square P_{n_r} \square C_{2k}$, so $P_{n_1 + 2} \square P_{n_2} \square \cdots \square P_{n_r} \square C_{2k} = P_{n_1 + 2} \square G$. Suppose for the sake of contradiction that there exists an exact, rainbow-free 3-coloring of $P_{n_1 + 2} \square G$, say $c : V(P_{n_1 + 2} \square G) \rightarrow \{\text{red, green, blue}\}$. Since we assume that $\mathrm{aw}(P_{n_1} \square G,3) = 3$, we have by Lemma~\ref{lem:generaloverlap} that

\[\left| c\left( \bigcup_{i = 3}^{n_1} V(G_i) \right) \right| = 1.\]

(Note that if $n_1 = 2$ this union is empty; this will not matter.) 
Without loss of generality, say each $G_i$, $3 \leq i \leq n_1$, is monochromatic red. 
By Proposition~\ref{prop:dominating}, red must appear in every $G_i$. Since $c$ is an exact 3-coloring, some vertices must also be assigned colors green and blue. We consider where these vertices may occur. By Lemma~\ref{lem:neighbors}, we have $|c(V(G_1)) \cup V(G_2))| \leq 2$ and $|c(V(G_{n_1 + 1})) \cup V(G_{n_1 + 2}))| \leq 2$, so we have without loss of generality that $c(V(G_1)) \cup V(G_2)) = \{\text{red, green}\}$ and $c(V(G_{n_1 + 1})) \cup V(G_{n_1 + 2})) = \{\text{red, blue}\}$. 
Note also that the vertex set 
\[A =  \bigcup_{i = 2}^{n_1 + 1} V(H_i)\]
induces an isometric subgraph of $P_{n_1 + 2} \square G$ isomorphic to $P_{n_1} \square G$. Since we assume $\mathrm{aw}(P_{n_1} \square G,3) =3$, we must have $|c(A)| \leq 2$.
Thus, we cannot have both $c(V(G_2)) = \{\text{red, green}\}$ and $c(V(G_{n_1 + 1})) = \{\text{red,blue}\}$. 
Without loss of generality, $G_2$ is monochromatic red. 

Our next goal is to show that $G_{n_1 + 1}$ is also monochromatic red. Assume not. Then there exists $x \in V(G_1)$ with $c(x) = \text{green}$ and $y \in V(G_{n_1 + 1})$ with $c(y) = \text{blue}$. By Lemma~\ref{lem: blue and green antipodes v2}, we may assume that \[x = (1,1,\dots, 1), y = (n_1+1, n_2, \dots, n_r, k+1).\]

Now, note that $d(x,y) = \diam(P_{n_1 + 2} \square G) - 1$. Many vertices in $G_{n_1 + 2}$ are also at distance $\diam(P_{n_1 + 2} \square G) - 1$ from $x$, and to avoid a rainbow 3-AP, all such vertices must be colored blue. In particular, consider 
\[v = (n_1 + 2, n_2, \dots, n_r, k + 2).\]
We must have $c(v) = \text{blue}$. Now consider $w = (2, 1, \dots, 1, 2)$. We have 
\[d(v,w) = n_1 + \sum_{i=2}^r (n_i - 1) + k = \diam(P_{n_1 + 2} \square G) - 1 = d(x,v),\]
so $(x,v,w)$ is a 3-AP, and is rainbow since $v$ is a vertex of $G_2$, which we know to be monochromatic red. We conclude that if $x \in V(G_1)$ is green and $y \in V(G_{n_1 + 1})$ is blue, then a rainbow 3-AP is unavoidable; thus, we may assume that $G_{n_1 + 1}$ is monochromatic red.

Now, we are nearly finished. Since $c$ is an exact 3-coloring, there must exist $x$ in $G_1$ and $y$ in $G_{n_1 + 2}$ which are colored green and blue, respectively. By Lemma~\ref{lem: blue and green antipodes v2}, we may assume that \[x = (1,1,\dots, 1), y = (n_1+2, n_2, \dots, n_r, k+1).\] 

Thus, 
\[d(x,y) = \diam(P_{n_1+2} \square G) = 2 + \diam(P_{n_1} \square G).\]
The assumption that $\aw(P_{n_1} \square G, 3) = 3$ implies that $\diam(P_{n_1} \square G)$ is even (since by Lemma~\ref{lem:oddpathcycles4}, $\diam(P_{n_1} \square G)$ odd implies $\mathrm{aw}(P_{n_1} \square G,3) = 4$). Thus, $\diam(P_{n_1 + 2}\square G) = d(x,y)$ is even. Hence, $x,y$ have a (red) midpoint, furnishing our final contradiction. We conclude that there does not exist a rainbow-free exact 3-coloring of $P_{n_1 + 2} \square G$, so $\mathrm{aw}(P_{n_1 + 2}\square G, 3) = 3$, as desired.
\end{proof}

Combining Lemma~\ref{lem:oddpathcycles4} with Propositions~\ref{prop:cycle times short lattice} and \ref{prop:lattice times cycle general} yields the following characterization.

\begin{theorem}
\label{thm:paths and one cycle product characterization}
    Let $G = P_{n_1}\square P_{n_2}\square \cdots \square P_{n_r} \square C_{2k}$ where $2\le n_1\le n_2\le \cdots \leq n_r$ and $k\ge 2$.  Then

    \[
\aw(G,3) = \left\{\begin{array}{ll} 3 & \text{if $\diam(G)$ is even,}\\
4 & \text{if $\diam(G)$ is odd.}

\end{array}   \right.\]

\end{theorem}

\begin{proof}
If $\diam(G) = \diam(P_{n_1}\square \cdots \square P_{n_r}) + k$ is even and $n_1 \in \{2,3\}$, then $\mathrm{aw}(G,3) = 3$ follows immediately from Proposition~\ref{prop:cycle times short lattice}. If $\diam(G) = \diam(P_{n_1}\square \cdots \square P_{n_r}) + k$ is even and $n_1 \geq 4$, then there exists some integer $t \geq 1$ such that $n_1 - 2t \in \{2,3\}$. Let $G' =  P_{n_1 - 2t}\square P_{n_2}\square \cdots \square P_{n_r} \square C_{2k}$. Observe that $\diam(G') = \diam(G) - 2t$ is even, so Proposition~\ref{prop:cycle times short lattice} implies that $\mathrm{aw}(G',3) = 3$. We now apply Proposition~\ref{prop:lattice times cycle general} to $G'$ $t$ times, incrementing the length of the first path by $2$ each time. This allows us to conclude that 
\[3 = \mathrm{aw}(G',3) = \mathrm{aw}(G,3).\]
Thus, if $\diam(G)$ is even, we have $\aw(G,3) = 3$. Finally, if $\diam(G)$ is odd, we have $\aw(G,3) = 4$ by Lemma~\ref{lem:oddpathcycles4}.
\end{proof}

The family of Cartesian products of rectangular lattices with precisely one even cycle may seem specific. However, with Theorem~\ref{thm:paths and one cycle product characterization}, we can apply Lemma~\ref{lem:g times path gives g times cycle} to quickly understand much more general products of even cycles and rectangular lattices.

\PathCycleThm*

\begin{proof}
If $\diam(G)$ is odd, we apply Lemma~\ref{lem:oddpathcycles4}. Next, suppose $\diam(G)$ is even. We proceed by induction on $s$. When $s = 1$, we have $\mathrm{aw}(G,3) = 3$ by Theorem~\ref{thm:paths and one cycle product characterization} (regardless of the number of paths in the product, so long as at least one factor is a path).   Fix $s > 1$ and suppose that for any $t \geq 1$ and any $k_1, k_2, \dots, k_{s-1} \geq 2$ and $n_1, n_2, \dots, n_t \geq 2$, we have 
\[\mathrm{aw}(P_{n_1} \square \cdots \square P_{n_t} \square C_{2k_1} \square \cdots \square C_{2k_{s-1}},3) = 3\]
if
\[\diam(P_{n_1} \square \cdots \square P_{n_t} \square C_{2k_1} \square \cdots \square C_{2k_{s-1}}) \text{ is even.}\]
Now, fix some $r \geq 1$ and some integers $k_1, k_2, \dots, k_{s} \geq 2$ and $n_1, n_2, \dots, n_r \geq 2$ so that $G = P_{n_1} \square \cdots \square P_{n_r} \square C_{2k_1} \square \cdots \square C_{2k_{s}}$ has even diameter. Set $G' = P_{n_1} \square \cdots \square P_{n_r} \square C_{2k_1} \square \cdots \square C_{2k_{s-1}}$, so $G = G' \square C_{2k_s}$. Observe, 
\[\diam(G) = \diam(G' \square C_{2k_s}) = \diam(G') + k_s = \diam(G' \square P_{k_s + 1}).\]
In particular, $G' \square P_{k_s + 1}$ has even diameter and is a Cartesian product of $s-1$ even cycles and $t = r+1$ paths. Thus, by the inductive hypothesis, $\mathrm{aw}(G' \square P_{k_s + 1},3) = 3$. Now by Lemma~\ref{lem:g times path gives g times cycle}, we have 
\[\mathrm{aw}(G,3) = \mathrm{aw}(G' \square C_{2k_s},3) = 3,\]
as desired.
\end{proof}

In fact, with a full understanding of products involving paths and cycles, we can quickly understand all products of even cycles.

\CycleCor*

\begin{proof}
If $\diam(G)$ is odd, apply Lemma~\ref{lem:oddpathcycles4} to establish that $\mathrm{aw}(G, 3) = 4$. If $\diam(G)$ is even, then consider 
\[G' = C_{2k_1} \square \cdots \square C_{2k_{s-1}}\square P_{k_s + 1}.\]
Observe that $\diam(G') = \sum_{i=1}^s k_i = \diam(G)$, so in particular, $\diam(G')$ is also even. Since $G'$ is a Cartesian product of one path and $s-1$ even cycles, we apply Theorem~\ref{thm: paths times cycles general characterization} to conclude that $\mathrm{aw}(G',3) = 3$. By Lemma~\ref{lem:g times path gives g times cycle}, this implies that $\mathrm{aw}(G,3) = 3$.
\end{proof}

\section*{AI disclosure}

No artificial intelligence was used in the preparation of this paper.

\section*{Acknowledgments}

Thank you to the Virtual Rainbow Research Workshop.


\end{document}